\documentclass[11pt]{amsart}
\usepackage{graphicx} % Required for inserting images
\usepackage{setspace}

\usepackage[margin=1in]{geometry} 
\usepackage{amsmath,amssymb,amsfonts,amsthm}
\usepackage{mathrsfs}
\usepackage{array}
\usepackage{longtable}
\usepackage{graphicx}
\usepackage{float}
\usepackage{tikz}
\usepackage[hidelinks]{hyperref}

\theoremstyle{plain}
\newtheorem{theorem}{Theorem}[section]
\newtheorem{lemma}[theorem]{Lemma}
\newtheorem{proposition}[theorem]{Proposition}

\newcounter{mainresult}

\newcounter{indcondition}
\renewcommand{\theindcondition}{\Alph{indcondition}}
\newtheorem*{Conjecture}{Conjecture}
\newtheorem{maintheorem}[mainresult]{Theorem}
\newtheorem{maincorollary}[mainresult]{Corollary}

\theoremstyle{definition}

\theoremstyle{remark}

\newcommand{\Q}{\mathbb{Q}}

\newcommand{\bbm}{\begin{bmatrix}}
\newcommand{\ebm}{\end{bmatrix}}

\makeatletter

\newcommand{\Rmnum}[1]{\expandafter\@slowromancap\romannumeral #1@}
\makeatother

\title{Newton-Okounkov polygons determine the Picard number} % 论文标题
\author{Yue Yu}  
\address{Department of Mathematics, Autonomous University of Barcelona, Spain}  
\email{Yue.Yu4@autonoma.cat} 
\date{\today} % 日期，可改为固定日期

\begin{document}

\begin{abstract}
Let $S$ be a smooth complex projective surface and $D$ be an arbitrary fixed ample $\mathbb{Q}$-divisor on $S$. We prove that as $v$ ranges over all rank-two valuations on the function field $K(S)$, the number of vertices of the Newton–Okounkov polygon $\Delta_v(D)$ takes on every integer value from $3$ to $2\rho(S)+2$.
\end{abstract}

\maketitle

\section{Introduction}

Since A. Okounkov introduced Newton–Okounkov bodies~\cite{Oko96}, R. Lazarsfeld and M. Mustaţă, as well as K. Kaveh and A. Khovanskii, have developed a theory of Newton–Okounkov bodies for big divisors on algebraic varieties. Given a big divisor $D$ on a projective variety $X$ and an admissible flag $Y_\bullet$, the Newton–Okounkov body $\Delta_{Y_\bullet}(D)$ encodes the asymptotic vanishing orders of sections of positive integer multiples of $D$ along the component of the flag. This construction allows for the study of linear systems on algebraic varieties using the methods of convex geometry~\cite{KK12,LM09}.

In the case of algebraic surfaces, Lazarsfeld and Mustaţă provided a description for Newton-Okounkov bodies using the Zariski decomposition~\cite[Theorem~6.4]{LM09}. Subsequently, A. Küronya, V. Lozovanu, and C. Maclean proved that Newton–Okounkov bodies on surfaces are always polygons~\cite[Theorem~B]{KLM12}. For a fixed ample divisor $D$, the area of these polygons is always $D^2/2$, though their shape varies depending on the choice of the flag. Consequently, a natural question arises: how much geometric information about the surface can be extracted from the shapes of these polygons?

One worth investigating is the Picard number $\rho(S)$ of a surface. J. Roé and T. Szemberg have studied the number of vertices of the Newton–Okounkov polygons associated with an ample divisor on a smooth projective surface $S$. They defined an invariant $\operatorname{mv}(S)$ in terms of configurations of curves on $S$ with negative definite intersection matrices. They proved that for any ample divisor $D$ on $S$, the possible numbers of vertices of $\Delta_{Y_\bullet}(D)$, as $Y_\bullet$ ranges over all admissible flags on $S$, are precisely
$$
\{3, 4, \ldots, \operatorname{mv}(S)\}.
$$
Furthermore, they established the bound $\operatorname{mv}(S) \leq 2\rho(S) + 1$. In particular, $\rho(S) = 1$ if and only if $\operatorname{mv}(S) = 3$~\cite[Theorem~1.1 and Corollary~5.2]{RS22}.

In our previous work, we further investigated the relationship between $\operatorname{mv}(S)$ and the Picard number $\rho(S)$ for small values of $\operatorname{mv}(S)$. We constructed two elliptic K3 surfaces, $S_1$ and $S_2$, with $\rho(S_1) = 3$ and $\rho(S_2) = 4$, yet $\operatorname{mv}(S_1) = \operatorname{mv}(S_2) = 7$.This example shows that even for elliptic K3 surfaces, $\operatorname{mv}(S)$ does not determine the Picard number when $\rho(S)>2$ ~\cite[Theorem~4.1]{Yu25}.

However, the situation changes if we consider flags on different birational models of $S$. Let $\pi:X\to S$ be a birational morphism from a smooth projective surface $X$, and let $Y_\bullet$ be an admissible flag on $X$. We can then consider the Newton–Okounkov polygon $\Delta_{Y_\bullet}(\pi^*D)$. Although the Picard number of the birational model $X$ can be made arbitrarily large through successive blowups, J. J. Moyano-Fernández, M. Nickel, and J. Roé proved that the number of vertices of these polygons remains bounded by a value depending on the original surface $S$~\cite[Theorem~A]{MFNR25}. Specifically, for any big Cartier divisor $D$ and any rank-two valuation $v$ on $K(S)$, we have
$$
\#\operatorname{Vert}\Delta_v(D)
\leq 2\rho(S)+2.
$$
They also proved that when $\rho(S)=1$, every ample divisor admits a Newton–Okounkov polygon with three vertices and another with four vertices~\cite[Theorem~B]{MFNR25}. They proposed the following conjecture~\cite[Section~1]{MFNR25}.

\begin{Conjecture} (Moyano-Fernández–Nickel–Roé). Let $S$ be a smooth projective surface, and let $D$ be an ample Cartier divisor on $S$. For any integer $k$ such that $3 \leq k \leq 2\rho(S)+2$, there exists a rank-two valuation $v$ on $K(S)$ such that $\Delta_v(D)$ has exactly $k$ vertices.
\end{Conjecture}

In this paper, we prove this conjecture. In fact, we show that all vertex counts within this range can be realized by infinitesimal flags on birational models obtained by a finite simple sequence of blowups.

\begin{maintheorem}\label{thm:main} Let $S$ be a smooth complex projective surface, and let $D$ be an ample $\mathbb{Q}$-divisor on $S$. For any integer $k$ such that $3\leq k\leq 2\rho(S)+2$, there exist a finite simple sequence of blowups $\pi:X\to S$ and an admissible flag $Y_\bullet = (X \supset E \supset \{p\})$, where $E$ is the exceptional curve produced by the final blowup, such that
$$
\#\operatorname{Vert} \Delta_{Y_\bullet}(\pi^*D) = k.
$$
\end{maintheorem}

Combining Theorem~\ref{thm:main} with the upper bound of Moyano-Fernández, Nickel, and Roé~\cite[Theorem~A]{MFNR25}, we obtain the following corollary.

\begin{maincorollary}\label{cor:picard} Let $S$ be a smooth complex projective surface, and let $D$ be any fixed ample $\mathbb{Q}$-divisor on $S$. Then
$$
\rho(S) = \frac{\displaystyle\max_v \#\operatorname{Vert} \Delta_v(D) - 2}{2},
$$
where $v$ ranges over all rank-two valuations on $K(S)$.
\end{maincorollary}

Therefore, the maximum number of vertices of the Newton–Okounkov polygons associated with any fixed ample divisor is sufficient to determine the Picard number of a surface. 

\subsection*{AI Statement.} Claude was used solely to improve the English of the manuscript. All mathematical results and proofs are due to the author.

\section{Preliminaries}\label{sec:preliminaries}

Throughout this paper, $S$ denotes a smooth complex projective surface. By a curve we mean a reduced and irreducible curve. We write $\equiv$ for numerical equivalence and denote the Picard number of $S$ by $\rho(S)$. We use $\widetilde C$ to denote the strict transform of a curve $C$ on a birational model of $S$. When there is no confusion, we use the same notation for a curve, its associated divisor and its numerical class. We say that a curve is ample if its associated divisor is ample. All linear spans, linear combinations and limits of numerical classes are taken in $N^1(S)_{\mathbb R}$ or in $N^1(X)_{\mathbb R}$, where $X$ is a birational model of $S$.

\subsection*{Simple blowups and the associated valuation}

Recall some facts about blowups on surfaces and the valuation defined by the last exceptional curve. Consider a sequence of point blowups $\pi:X=X_n\longrightarrow X_{n-1}\longrightarrow\cdots \longrightarrow X_0=S$. Let $p_i$ be the center of the $i$-th blowup. We say that a sequence of blowups is simple if, for each $i>1$, $p_i$ lies on the exceptional curve created by the preceding blowup. Such a center is called free if it lies on only one exceptional curve and satellite if it lies on two.

On the birational model $X$, let $E_i$ and $E_i^*$ denote the strict and total transforms, respectively, of the $i$-th exceptional curve. We call the final exceptional curve $E=E_n$ the flag curve and $E_1,\ldots,E_{n-1}$ the non-flag exceptional curves. For $j>i$, we write $p_j\succ p_i$ if the center $p_j$ lies on the strict transform of the $i$-th exceptional curve.

We recall the intersection and proximity formulas~\cite[Chapters~3, 4, 8]{CA00}. We have $E_i^*\cdot E_j^*=-\delta_{ij}$ and $E_i=E_i^*-\sum_{p_j\succ p_i}E_j^*$. The intersection matrix of the strict transforms of the exceptional curves is negative definite. Hence, there is a unique exceptional divisor $F$ satisfying $F\cdot E_i=0$ for $i<n$ and $F\cdot E=-1$. We can write it more precisely as $F=\sum_i b_iE_i^*$, where the coefficients satisfy $b_n=1$ and $b_i=\sum_{p_j\succ p_i}b_j$ for $i<n$.

For a curve $C\subset S$, let $m_i(C)$ be the multiplicity of its strict transform on $X_{i-1}$ at $p_i$. Then $\widetilde C=\pi^*C-\sum_i m_i(C)E_i^*$. We denote by $v$ the valuation associated with the final exceptional curve $E$. A direct calculation gives
$$
\begin{aligned}
v(C)&=\operatorname{ord}_E(\pi^*C)
     =F\cdot\widetilde C
     =\sum_i b_i m_i(C),\\
\delta&:=-F^2
       =\sum_i b_i^2
       =\operatorname{coeff}_E(F).
\end{aligned}
$$

\subsection*{Intersection numbers and negative definiteness}

For distinct curves $C,Z\subset S$, by~\cite[Proposition~2.15]{GR21}, we have $C\cdot Z\geq\frac{v(C)v(Z)}{\delta}$.

Let $C_1,\ldots,C_s$ be numerically independent ample curves on $S$, and set $V=\operatorname{Span}_{\mathbb R}(C_1,\ldots,C_s)\subset N^1(S)_{\mathbb R}$. Since $V$ contains ample classes, the intersection form defined on $V$ is nondegenerate by the Hodge index theorem~\cite[Chapter~V, \S1]{Har77}. Hence there is a unique rational class $U\in V$ such that $U\cdot C_i=v(C_i)$ for $1\leq i\leq s$. 

\begin{lemma}\label{lem:negative}
With the above notation, if $U^2>\delta$, then the strict transforms of $C_1,\ldots,C_s$ and the non-flag exceptional curves on $X$ have a negative definite intersection matrix.
\end{lemma}

\begin{proof}
The strict transforms of $C_1,\ldots,C_s$ and the non-flag exceptional curves are all orthogonal to divisor class $\pi^*U-F$, whose square is $(\pi^*U-F)^2=U^2-\delta>0$. These curves are numerically independent. The result follows from the Hodge index theorem.
\end{proof}

\subsection*{Curves with prescribed contact}

Let $\pi:X=X_n\longrightarrow X_{n-1}\longrightarrow\cdots \longrightarrow X_0=S$ be a sequence of simple blowups on $S$. Recall that for any ample $\mathbb Q$-divisor $M$ on $S$, there exist a positive integer $b$ and a very ample divisor $H_0$ on $X$ such that $\pi_*H_0\equiv bM$ and $bM$ is an integral very ample divisor. To show this, let $G$ be a very ample divisor on $X$. For a sufficiently large and divisible integer $b$, both $bM$ and $bM-\pi_*G$ are very ample. Then $H_0=G+\pi^*(bM-\pi_*G)$ satisfies the required conditions.

\begin{lemma}\label{lem:contact}
Let $M$ be a rational ample divisor on $S$ such that $\pi^*M-F$ is nef. Fix an integral divisor $T$ on $S$ and let $z,z'\in E$ be distinct general points. Then for all sufficiently large $m$, we can find an ample curve $C(m)\subset S$ such that $C(m)\equiv u_mM+T$, where $u_m$ is a positive integer. Moreover, we may choose $C(m)$ so that its strict transform $\widetilde C(m)$ is smooth on $X$ and satisfies either of the following conditions.
$$
\widetilde C(m)|_E=a_mz
\qquad\text{or}\qquad
\widetilde C(m)|_E=a_mz+z'.
$$

Here $a_m$ is a positive integer. In both cases, as $m\to\infty$, we have
$$
a_m\to\infty
\qquad
\frac{u_m}{a_m}\longrightarrow1,
\qquad
\frac{v(C(m))}{a_m}\longrightarrow\delta.
$$
\end{lemma}

\begin{proof}
We may choose a positive integer $\ell$ such that $P=\ell(\pi^*M-F)$ is integral. Let $H_0$ be a very ample divisor on $X$ such that $\pi_*H_0\equiv bM$. Consider the divisor $L_m=mP+NH_0+\pi^*T$, where $N$ is a positive integer to be chosen later.

Since $E\simeq\mathbb P^1$ and $L_m\cdot E=m\ell+NH_0\cdot E$, we may choose a nonzero section $s_E\in H^0(E,\mathcal O_E(L_m))$ whose zero divisor is either $a_mz$ or $a_mz+z'$, where
$$
a_m=
\begin{cases}
m\ell+NH_0\cdot E
& \text{in the first case},\\
m\ell+NH_0\cdot E-1
& \text{in the second case}.
\end{cases}
$$

Consider the exact sequence
$$
0\longrightarrow\mathcal O_X(L_m-E)
\longrightarrow\mathcal O_X(L_m)
\longrightarrow\mathcal O_E(L_m)
\longrightarrow0.
$$

Since $P$ is nef and $H_0$ is very ample, by Fujita's vanishing theorem~\cite[Theorem~1.4.35]{Laz04}, we may choose a fixed sufficiently large integer $N$ such that $H^1(X,\mathcal O_X(L_m-E))=0$ and $H^i(X,\mathcal O_X(L_m-E-(i+1)H_0))=0$ for every $m\geq0$ and $i=1,2$. The first vanishing implies that the restriction map $H^0(X,\mathcal O_X(L_m))\longrightarrow H^0(E,\mathcal O_E(L_m))$ is surjective. Hence we can lift $s_E$ to a section $s_0\in H^0(X,\mathcal O_X(L_m))$ such that $s_0|_E=s_E$. The equations $H^i(X,\mathcal O_X(L_m-E-(i+1)H_0))=0$ for $i=1,2$ imply that $\mathcal O_X(L_m-E-H_0)$ is $0$-regular with respect to $H_0$. Hence, by~\cite[Theorem~1.8.5(i)]{Laz04}, $L_m-E-H_0$ is globally generated. Since $H_0$ is very ample, it follows that $L_m-E=(L_m-E-H_0)+H_0$ is very ample.

We show that the curve is smooth and irreducible. Let $e\in H^0(X,\mathcal O_X(E))$ be the section defining $E$. Consider the linear system given by $\lambda s_0+et$, where $\lambda\in\mathbb C$ and $t\in H^0(X,\mathcal O_X(L_m-E))$. For $\lambda\neq0$, the corresponding divisor has the prescribed intersection with $E$. Since $L_m-E$ is very ample and $e$ does not vanish outside $E$, the sections $et$ give an embedding of $X\setminus E$ into a projective space. Hence the rational map defined by this linear system has a two-dimensional image. Moreover, the only base points are the zeros of $s_E$. By Bertini's theorems~\cite[Theorems~4.1 and 5.3]{Kle98}, the general member is irreducible and smooth outside the base points.

We check smoothness at $z$. Since $L_m-E$ is globally generated, we can vary the value of $t$ at $z$. This allows us to vary the derivative normal to $E$ at $z$ without changing the restriction to $E$. Hence the divisor defined by a general lift is smooth at $z$. In the second case, the simple zero at $z'$ gives a transverse intersection at this point. We therefore obtain a smooth irreducible curve in $|L_m|$ with the prescribed intersection with $E$. 

Write $C(m)$ for the image on $S$ of a general member of this linear system. We have $C(m)\equiv(m\ell+Nb)M+T$ and $v(C(m))=m\ell\delta+NH_0\cdot F$. We let $u_m:=m\ell+Nb$. Since $N$ is fixed, we can obtain $\frac{u_m}{a_m}\longrightarrow1$ and $\frac{v(C(m))}{a_m}\longrightarrow\delta$ as $m\to\infty$. We also have $\frac{C(m)}{a_m}\longrightarrow M$. Hence, $C(m)$ is ample for large $m$ because of the openness of the ample cone~\cite[Chapter~1]{Laz04}.
\end{proof}

\section{Construction of negative configurations}\label{sec:construction}

We fix a rational ample divisor $D$ on $S$. In this section, we construct a negative definite configuration consisting of the strict transforms of some ample curves on $S$ and the non-flag exceptional curves. Moreover, $D$ is numerically equivalent to a positive linear combination of these ample curves.

\begin{proposition}\label{prop:negative-configuration}
For each integer $0\leq r\leq\rho(S)-1$, there are numerically independent ample curves
$C_1,\ldots,C_r,B\subset S$ and a simple sequence of blowups $\pi:X\to S$ with the following properties.

\begin{enumerate}

\item The configuration $\Gamma=\{\widetilde C_1,\ldots,\widetilde C_r,\widetilde B, E_1,\ldots,E_{n-1}\}$ has a negative definite intersection matrix.

\item The non-flag exceptional curves form a connected tree meeting $E$ at a single point $q$. Each of $\widetilde C_1,\ldots,\widetilde C_r,\widetilde B$ meets this tree and $\Gamma$ is connected.. Moreover, each $\widetilde C_i$ is disjoint from $E$. $\widetilde B$ meets $E$ transversely at a single point $p\neq q$. We call $B$ the bridge curve.

\item $D\equiv\sum_{i=1}^r d_iC_i+d_BB$, $d_i,d_B\in\mathbb Q_{>0}$.

\end{enumerate}
\end{proposition}

\begin{proof}

Let $H$ be a positive integer multiple of $D$ such that $H$ is an integral divisor. We allow this multiple to vary during the induction.

\noindent\textbf{The condition of the induction.} Suppose that we have constructed $s$ ample curves $C_1,\ldots,C_s$, where $0\leq s\leq r$. We require the following conditions at each step of the induction.

Condition~(\refstepcounter{indcondition}\theindcondition\label{cond:nef}): To apply Lemma~\ref{lem:contact}, we choose an ample rational divisor $M$ such that $\pi^*M-F$ is nef.

Condition~(\refstepcounter{indcondition}\theindcondition\label{cond:positive}): $C_1,\ldots,C_s,M$ are numerically independent and $H$ is a positive linear combination of them.

Condition~(\refstepcounter{indcondition}\theindcondition\label{cond:intersections}): We require that $H\cdot C_i=M\cdot C_i=v(C_i)$ for $1\leq i\leq s$. The equality $M\cdot C_i=v(C_i)$ ensures that $\pi^*M-F$ is orthogonal to $\widetilde C_i$. The equality $H\cdot C_i=v(C_i)$ will be used to control the order in which the curves enter the negative part in Section~\ref{sec:negative-part}.

Condition~(\refstepcounter{indcondition}\theindcondition\label{cond:bounds}): We require that $\delta<H\cdot M<H^2$. The first inequality ensures that the prescribed number of blowups exceeds the order of contact for sufficiently large $m$. The second inequality will be used to prove negative definiteness.

\noindent\textbf{The beginning of the induction.} When $s=0$, we blow up a point $O\in S$ and denote the exceptional curve by $E$. In this case, $F=E$ and $\delta=1$. Then we choose a very ample integral multiple $A$ of $D$ and set $M=A$ and $H=2A$. Since the hyperplanes through $O$ give a base-point-free linear system on the blowup, $\pi^*M-F$ is nef. Moreover, we have $1<2A^2<4A^2$. Thus, all the conditions~(\ref{cond:nef})--(\ref{cond:bounds}) are satisfied.

\noindent\textbf{The Induction Step} Assume that we have constructed $C_1,\ldots,C_s$ and that conditions~(\ref{cond:nef})--(\ref{cond:bounds}) hold for some $0\leq s\leq r$. If $s<r$, we construct $C_{s+1}$ so that these conditions still hold at the next step. If $s=r$, we construct the bridge curve $B$. Write $\pi:X\to S$ for the current model and let $V=\operatorname{Span}_{\mathbb R}(C_1,\ldots,C_s)$. Let $F$ and $\delta$ be as in Section~\ref{sec:preliminaries}. By condition~(\ref{cond:positive}), we have $H\notin V$ and $M\in V+\mathbb RH$.

Choose two distinct general points $z,z'\in E$ which are not in the strict transforms of $C_1,\ldots,C_s$ and the other exceptional curves. By Lemma~\ref{lem:contact}, for any fixed integral divisor $T$ and all sufficiently large $m$, we can construct an ample curve $C(m)\equiv u_mM+T$ whose strict transform is smooth and satisfies
$$
\widetilde C(m)|_E=
\begin{cases}
a_mz & \text{if }s<r,\\
a_mz+z' & \text{if }s=r.
\end{cases}
$$
Moreover, as $m\to\infty$, we have
$$
a_m\longrightarrow\infty,
\qquad
\frac{C(m)}{a_m}\longrightarrow M,
\qquad
\frac{v(C(m))}{a_m}\longrightarrow\delta.
$$

If $s<r$, we choose $T\notin V+\mathbb RH$. This is possible since $s+1<\rho(S)$. As $M\in V+\mathbb RH$, we have $C(m)\notin V+\mathbb RH$. In particular, $C(m)\notin V$ and $H\notin V+\mathbb RC(m)$. If $s=r$, we choose $T\in V$. Then $V+\mathbb RC(m)=V+\mathbb RM$, which contains $H$.

In both cases, starting at $z$, we perform $a_m$ blowups along the branch of $\widetilde C(m)$. At each of these blowups, the order of contact between the strict transforms of $\widetilde C(m)$ and $E$ decreases by one. The first center is free and the next $a_m-1$ centers are satellite points. After $a_m$ blowups, we continue along the same branch with free blowups. Let $k_m>a_m$ be the total number of blowups performed at this step. We will confirm $k_m$ below.

Let $\pi_m:X_m\to S$ be the resulting birational model. Denote by $v_m$ and $F_m$ the valuation and the dual divisor associated with the last exceptional curve, respectively. Set $\delta_m=-F_m^2$.

Each new center has weight one. Since the first $a_m$ centers lie on the successive strict transforms of $E$, the weight of the center corresponding to $E$ becomes $a_m$. By the proximity relations, the weights of all previous centers are therefore multiplied by $a_m$. The strict transform of $C(m)$ has multiplicity one at each new center, while the strict transforms of $C_1,\ldots,C_s$ avoid all these centers. Hence we obtain
$$
\begin{aligned}
\delta_m&=a_m^2\delta+k_m,\\
v_m(C_i)&=a_mv(C_i)
\qquad(1\leq i\leq s),\\
v_m(C(m))&=a_mv(C(m))+k_m.
\end{aligned}
$$

Let $H_m=a_mH$. For every $1\leq i\leq s$ we have $v_m(C_i)=H_m\cdot C_i$. To obtain the same equality for $C(m)$, we take $k_m=a_m\bigl(H\cdot C(m)-v(C(m))\bigr)$ when $s<r$. We take $k_m=a_m\bigl(H\cdot C(m)-v(C(m))\bigr)+1$ when $s=r$. In the second case $v_m(C(m))=H_m\cdot C(m)+1$. As we will see in Section~\ref{sec:negative-part}, this ensures that the bridge curve is the first non-exceptional curve to enter the negative part in the even case. In both cases, as $m\to\infty$, $\frac{k_m}{a_m^2}\longrightarrow H\cdot M-\delta>0$. In particular, $k_m>a_m$ for sufficiently large $m$. We also have $\frac{\delta_m}{a_m^2}\longrightarrow H\cdot M$, $\frac{v_m(C(m))}{a_m^2}\longrightarrow H\cdot M$.

We then show that the extended configuration is negative definite. Since $\frac{1}{a_m}C(m)\to M\notin V$, the curves $C_1,\ldots,C_s,C(m)$ are numerically independent for large $m$. Let $V_m=V+\mathbb RC(m)$, and let $U_m\in V_m$ be the class defined as in Section~\ref{sec:preliminaries}. For every $1\leq i\leq s$, we have $\frac{1}{a_m}U_m\cdot C_i =\frac{v_m(C_i)}{a_m} =H\cdot C_i$. For $C(m)$, we have $\frac{1}{a_m^2}U_m\cdot C(m)=\frac{v_m(C(m))}{a_m^2}\longrightarrow H\cdot M$. The basis $C_1,\ldots,C_s,\frac{1}{a_m}C(m)$ converges to the limiting basis $C_1,\ldots,C_s,M$. By the Hodge index theorem, the intersection form on the space spanned by $C_1,\ldots,C_s,M$ is nondegenerate. Since both the intersection numbers of the basis elements and the prescribed intersection numbers converge, the coordinates of $\frac{1}{a_m}U_m$ in the varying basis $C_1,\ldots,C_s,\frac{1}{a_m}C(m)$ converge to those of $H$ in the limiting basis. Therefore, we have $\frac{1}{a_m}U_m\longrightarrow H$. By condition~(\ref{cond:positive}), all the coordinates of $\frac{1}{a_m}U_m$ are strictly positive for sufficiently large $m$. It follows that $\frac{U_m^2-\delta_m}{a_m^2}\longrightarrow H^2-H\cdot M>0$. Thus, we have $U_m^2>\delta_m$ for sufficiently large $m$. By Lemma~\ref{lem:negative}, the extended configuration is negative definite.

Suppose now that $s<r$. To continue the induction, we need to find a rational ample divaisor $M'$ such that $H_m$ and $M'$ satisfy conditions~(\ref{cond:nef})--(\ref{cond:bounds}) on the new model. By our choices of $T$ and $k_m$, we have $H_m\notin V_m$ and $H_m\cdot C_i=U_m\cdot C_i=v_m(C_i)$ for every $C\in\{C_1,\ldots,C_s,C(m)\}$. Therefore, $0\neq H_m-U_m\in V_m^\perp$. For a sufficiently small positive rational number $\varepsilon$, we set $M'=H_m+\varepsilon(H_m-U_m)$. Then $M'\notin V_m$ and $M'\cdot C_i=H_m\cdot C_i=v_m(C_i)$ for every constructed curve $C_i$.

Moreover, we may write $H_m=\frac{1}{1+\varepsilon}M'+\frac{\varepsilon}{1+\varepsilon}U_m$. Since $U_m$ is a strictly positive linear combination of $C_1,\ldots,C_s,\frac{1}{a_m}C(m)$. Thus, $H_m$ is a positive linear combination of $C_1,\ldots,C_s,C(m)$ and $M'$. Since $U_m^2>0$ and $H_m-U_m$ is nonzero and orthogonal to $U_m$, the Hodge index theorem gives $(H_m-U_m)^2<0$. A simple calculation gives $H_m\cdot M'=H_m^2+\varepsilon(H_m-U_m)^2<H_m^2$. On the other hand, $\frac{H_m^2-\delta_m}{a_m^2}\longrightarrow H^2-H\cdot M>0$. Hence $H_m^2>\delta_m$ for large $m$. By taking $\varepsilon$ small enough, we have 
$$
\delta_m<H_m\cdot M'<H_m^2.
$$

It remains to check that $M'$ is ample and $\pi_m^*M'-F_m$ is nef. Let $Z$ be any curve on $S$ different from all the constructed curves. By the intersection inequality in Section~\ref{sec:preliminaries}, for every $C\in\{C_1,\ldots,C_s,C(m)\}$, we have
$$
C\cdot Z\geq\frac{v_m(C)v_m(Z)}{\delta_m}
=\frac{U_m\cdot C}{\delta_m}v_m(Z).
$$
Since $U_m$ is a positive linear combination of these curves, multiplying the above inequalities by the corresponding coefficients and summing gives
$$
U_m\cdot Z\geq\frac{U_m^2}{\delta_m}v_m(Z).
$$
It follows that
$$
(\pi_m^*M'-F_m)\cdot\widetilde Z
=M'\cdot Z-v_m(Z)
\geq\left(M'-\frac{\delta_m}{U_m^2}U_m\right)\cdot Z.
$$

As $m\to\infty$, we have $\frac{1}{a_m}\left(H_m-\frac{\delta_m}{U_m^2}U_m\right)\longrightarrow\left(1-\frac{H\cdot M}{H^2}\right)H$. The limit is ample since $H\cdot M<H^2$. Hence, $H_m-\frac{\delta_m}{U_m^2}U_m$ is ample when $m$ is large enough. Fix such a sufficiently large $m$. Since $M'$ tends to $H_m$ as $\varepsilon\to 0$, the openness of the ample cone implies that both $M'$ and $M'-\frac{\delta_m}{U_m^2}U_m$ are ample for sufficiently small $\varepsilon>0$.

Thus $(\pi_m^*M'-F_m)\cdot\widetilde Z>0$. $(\pi_m^*M'-F_m)$ is orthogonal to the strict transforms of $C_1,...,C_s,C(m)$, and has nonnegative intersection number with every exceptional curve. Hence $(\pi_m^*M'-F_m)$ is nef. Therefore, all the conditions for the next step are satisfied. We set $C_{s+1}=C(m)$ and replace $H$ and $M$ by $H_m$ and $M'$, respectively.

\noindent\textbf{The final step.} When $s=r$, we set $B_m=C(m)$. Since $B_m\equiv u_mM+T$ with $T\in V$, we have $V+\mathbb RB_m=V+\mathbb RM$. The negative definiteness has already been proved. It remains to show that $D$ can be written as a positive linear combination of $C_1,...,C_r,B_m$ and to check the intersections of their strict transforms with the exceptional curves.

The coordinates of $H$ in the basis $C_1,\ldots,C_r,M$ are strictly positive. Since $\frac{1}{a_m}B_m\to M$, the same holds in the basis $C_1,\ldots,C_r,\frac{1}{a_m}B_m$ for large $m$. As $H$ is a positive multiple of $D$, we obtain
$$
D\equiv\sum_{i=1}^r d_iC_i+d_BB_m,
\qquad
d_i,d_B\in\Q_{>0}.
$$

Fix such an $m$ and take $B=B_m$. The last blowup is free, so removing the flag curve $E$ leaves a connected exceptional tree meeting $E$ at a single point $q$. Each $\widetilde C_i$ meets the non-flag exceptional tree and is disjoint from $E$. Moreover, $\widetilde B$ meets the non-flag exceptional tree at $z'$ and meets $E$ transversely at a single point $p\neq q$.
\end{proof}

\section{Negative part}\label{sec:negative-part}

We use the construction in the proof of Proposition~\ref{prop:negative-configuration}. We keep the choice of $T$ in the final step open for now. Let $H$ and $M$ be the divisors obtained just before constructing the bridge curve, and let $V=\operatorname{Span}_{\mathbb R}(C_1,\ldots,C_r)$. Recall that $H$ is a positive multiple of $D$ and
$$
M\cdot C_i=H\cdot C_i
\qquad(1\leq i\leq r).
$$

For any fixed integral divisor $T$ whose numerical class lies in $V$, we apply the final step of the construction and take $m$ sufficiently large. Write $\pi=\pi_m$, $B=B_m$, and denote the final exceptional curve by $E$. Let $v_m$ and $F_m$ denote the valuation and the dual divisor associated with $E$, respectively, and set $\delta_m=-F_m^2$. We have $B\equiv u_mM+T$, $v_m(B)=a_mH\cdot B+1$, and $v_m(C_i)=a_mH\cdot C_i$ $(1\leq i\leq r)$. By Proposition~\ref{prop:negative-configuration}, we have
$$
D\equiv\sum_{i=1}^{r}d_iC_i+d_BB,
$$
where $d_i,d_B>0$. The configuration $\Gamma=\{\widetilde C_1,\ldots,\widetilde C_r, \widetilde B,E_1,\ldots,E_{n-1}\}$ is negative definite. 

By the entry time of a curve, we mean the infimum of the values of $t$ for which it is a component of $N_t$.

\begin{lemma}\label{lem:support-entry}
Let $\mu=\sum_{i=1}^{r}d_iv_m(C_i)+d_Bv_m(B)$. Then $D_t=\pi^*D-tE$ is big for $0\leq t<\mu$, pseudoeffective at $t=\mu$, and not pseudoeffective for $t>\mu$. Write $D_t=P_t+N_t$ for its Zariski decomposition on $[0,\mu]$. Then $P_\mu\equiv0$, $\operatorname{Supp}(N_\mu)=\Gamma$, and every $N_t$ is supported on $\Gamma$. The coefficients of $N_t$ are nondecreasing in $t$. Every non-flag exceptional curve is contained in $\operatorname{Supp}(N_t)$ for all $0<t\leq\mu$. Each of the curves $\widetilde C_1,\ldots,\widetilde C_r,\widetilde B$ has an entry time in $(0,\mu)$.
\end{lemma}

\begin{proof}
Let $N_*=\sum_{i=1}^rd_i\bigl(\pi^*C_i-v_m(C_i)E\bigr)+d_B\bigl(\pi^*B-v_m(B)E\bigr)$. Since $D\equiv\sum_{i=1}^rd_iC_i+d_BB$, we have $\pi^*D-\mu E\equiv N_*$. All the constructed curves pass through the first blow-up center, and the entire blow-up sequence is simple. Hence each non-flag exceptional curve appears with a positive coefficient in the total transform of each constructed curve. Consequently, $N_*$ is an effective divisor whose support is precisely $\Gamma$.

By Proposition~\ref{prop:negative-configuration}, the intersection matrix of $\Gamma$ is negative definite. Hence, by the uniqueness of the Zariski decomposition, we have $P_\mu\equiv 0$ and $N_\mu=N_*$. In particular, $D_\mu$ is pseudoeffective but not big. Since $\pi^*D$ is big and $D_t=\left(1-\frac{t}{\mu}\right)\pi^*D+\frac{t}{\mu}D_\mu$, it follows that $D_t$ is big for all $0\leq t<\mu$.

Now, suppose there exists $t>\mu$ such that $D_t$ remains pseudoeffective. Then $D_\mu=\left(1-\frac{\mu}{t}\right)\pi^*D+\frac{\mu}{t}D_t$ would be big, which contradicts $P_\mu\equiv0$. Therefore, $\mu$ is indeed the pseudoeffective threshold. By Proposition~2.1 of Küronya–Lozovanu–Maclean~\cite{KLM12}, the coefficients of $N_t$ are continuous, nondecreasing and piecewise affine functions of $t$. Therefore, $0\leq N_t\leq N_\mu$. In particular, $\operatorname{Supp}(N_t)\subseteq\Gamma$. It remains to show that all non-flag exceptional curves belong to the negative part for $t>0$. Fix $0<t\leq\mu$ and suppose that $E_i$ is not contained in $\operatorname{Supp}(N_t)$ for some $i<n$. Then $0\leq P_t\cdot E_i = -tE\cdot E_i - N_t\cdot E_i \leq 0$. Consequently, $E\cdot E_i=N_t\cdot E_i=0$. Thus, no non-flag exceptional curve outside $\operatorname{Supp}(N_t)$ meets $E$ or any exceptional component of $N_t$. This contradicts the connectedness of the exceptional tree.

Finally, for each $C\in\{C_1,\ldots,C_r,B\}$, we have $P_0\cdot\widetilde C=D\cdot C>0$. By continuity, $P_t\cdot\widetilde C>0$ for sufficiently small $t>0$. On the other hand, the coefficient of $\widetilde C$ in $N_\mu$ is strictly positive and remains positive for $t$ sufficiently close to $\mu$. Hence its entry time lies in $(0,\mu)$.
\end{proof}

\subsection{Even case}

\begin{proposition}\label{prop:even}
   Let $D$ be an ample rational divisor on a smooth complex projective surface $S$. For any integer $1\leq r\leq\rho(S)-1$, we may choose the ample curves $C_1,\ldots,C_r,B$ and the morphism $\pi:X\to S$ in Proposition~\ref{prop:negative-configuration} so that the strict transforms of these curves enter the negative part of $D_t=\pi^*D-tE$ at distinct times. Among them, $\widetilde B$ enters first.
\end{proposition}

\begin{proof}

Let $n_i(t)$ and $n_B(t)$ be the coefficients of $\widetilde C_i$ and $\widetilde B$ in $N_t$. By Lemma~\ref{lem:support-entry}, every non-flag exceptional curve is a component of $N_t$ for $0<t\leq\mu$. Hence
$$
P_t-\pi^*\left(D-\sum_{i=1}^rn_i(t)C_i-n_B(t)B\right)
$$
is an exceptional class orthogonal to all non-flag exceptional curves. It is therefore a multiple of $F_m$. Since $E$ is not a component of $N_t$ and its coefficient in $F_m$ is $\delta_m$, comparing the coefficients of $E$ gives

\begin{equation}\label{eq:positive-part}
\begin{aligned}
P_t\equiv{}&\pi^*\left(D-\sum_{i=1}^{r}n_i(t)C_i-n_B(t)B\right)-\frac{t-\sum_{i=1}^{r}n_i(t)v_m(C_i)-n_B(t)v_m(B)}{\delta_m}F_m.
\end{aligned}
\end{equation}

Before the first entry of a nonexceptional curve, we have $P_t\equiv\pi^*D-\frac{t}{\delta_m}F_m$, see also ~\cite[Proposition~3.10]{GMMM25}. For $C\in\{C_1,\ldots,C_r,B\}$, we have $P_t\cdot\widetilde C=D\cdot C-\frac{t}{\delta_m}v_m(C)$. These intersection numbers decrease strictly with $t$ and are positive before the first entry time. By continuity, $P_t$ is orthogonal to each curve at its entry time. Hence the first entry time is
$$
\tau_{\mathrm{first}}=\delta_m\min_{C\in\{C_1,\ldots,C_r,B\}}\frac{D\cdot C}{v_m(C)}.
$$
Since $H$ is a positive multiple of $D$, it suffices to compare the ratios $\frac{H\cdot C}{v_m(C)}$. For every $1\leq i\leq r$, we have $\frac{H\cdot B}{v_m(B)}=\frac{H\cdot B}{a_mH\cdot B+1}<\frac{1}{a_m}=\frac{H\cdot C_i}{v_m(C_i)}$. Hence $\widetilde B$ enters the negative part first. 

Since there is nothing to prove when $r=1$, we assume $r\geq2$. It remains to choose $T$ so that no two of the curves $\widetilde C_1,\ldots,\widetilde C_r$ enter the negative part at the same time. Let $I\subseteq\{1,\ldots,r\}$ and let $j,k$ be two distinct indices in $\{1,\ldots,r\}\setminus I$. We think of $I$ as the set of indices of the curves that have already entered the negative part, and of $j,k$ as the indices of two curves that may enter at the same time. Consider the vector space
$$
\operatorname{Span}_{\mathbb R}
\bigl(\{C_i:i\in I\}\cup\{C_j,C_k\}\bigr).
$$
Since the curves are numerically independent, this space has dimension $|I|+2$. Choose a nonzero rational class $Z$ in this space such that
\begin{equation}\label{eq:separating-class}
H\cdot Z=0,\qquad C_i\cdot Z=0\quad(i\in I).
\end{equation}

Such a class exists since we have only $|I|+1$ homogeneous linear equations in $|I|+2$ unknowns, with rational coefficients. By the Hodge index theorem, we have $Z^2<0$. Since $Z\in V$, the equation $T\cdot Z=0$ defines a proper hyperplane in $V$.

For each triple $(I,j,k)$, we choose one such class $Z$. Since there are only finitely many such triples, we obtain finitely many hyperplanes in $V$. We then choose a rational class $T\in V$ outside all these hyperplanes. Since the classes of $C_1,\ldots,C_r$ form a rational basis of $V$, we may clear denominators and choose $T$ to be an integral linear
combination of $C_1,\ldots,C_r$. With this choice of $T$, we construct the bridge curve $B=B_m\equiv u_mM+T$ for any sufficiently large $m$ as in Section~\ref{sec:construction}.

We can write $Z=\sum_{i\in I\cup\{j,k\}}z_iC_i$ and $\widetilde Z:=\sum_{i\in I\cup\{j,k\}}z_i\widetilde C_i$. For $i\in I$, we have $P_\tau\cdot\widetilde C_i=0$ since $\widetilde C_i$ is a component of $N_\tau$. By continuity, we also have $P_\tau\cdot\widetilde C_j=P_\tau\cdot\widetilde C_k=0$. Hence $P_\tau\cdot\widetilde Z=0$. Since $H$ is a positive multiple of $D$ and $M-H\in V^\perp$,
equation~\eqref{eq:separating-class} gives $D\cdot Z=M\cdot Z=0$. Hence, $B\cdot Z=(u_mM+T)\cdot Z=T\cdot Z$. Moreover, $F_m\cdot\widetilde Z=\sum_i z_iv_m(C_i)=a_mH\cdot Z=0$. Using~\eqref{eq:positive-part} at $\tau$, and writing $n_i=n_i(\tau)$ and $n_B=n_B(\tau)$, we obtain $0=P_\tau\cdot\widetilde Z=\left(D-\sum_{i\in I}n_iC_i-n_BB\right)\cdot Z =-n_BT\cdot Z$. Since $\widetilde B$ entered the negative part first, we have $n_B>0$. Hence $T\cdot Z=0$, which contradicts the choice of $T$.
\end{proof}

\subsection{Odd case}

\begin{proposition}\label{prop:odd}
   Let $S,D$ and $r$ be as in Proposition~\ref{prop:even}. We may choose the ample curves $C_1,\ldots,C_r,B$ and the morphism $\pi:X\to S$ in Proposition~\ref{prop:negative-configuration} so that the strict transforms of these curves enter the negative part of $D_t=\pi^*D-tE$ at distinct times. Among them, $\widetilde C_1$ enters first, followed by $\widetilde B$.
\end{proposition}

\begin{proof}
We start the induction in the proof of Proposition~\ref{prop:negative-configuration} at $s=1$. Since $\rho(S) \geq 2$, we can choose a smooth irreducible ample curve $A$ whose numerical class is not proportional to that of $D$. Then, we choose a sufficiently small positive rational number $\varepsilon$ such that $D' = D - \varepsilon A$ is ample. Let $C_1=A$ and choose a sufficiently large positive multiple $H$ of $D'$ such that $H$ is integral and $H-A$ is ample. We carry out the induction in Section~\ref{sec:construction} with respect to $D'$. In particular, $H$ remains a positive multiple of $D'$ throughout the induction.

Set $n=H\cdot A$. We choose a point $O\in A$ and perform a sequence of $n$ blowups along $A$, starting at $O$. Since $A$ is smooth, all the infinitely near points are free. Thus, $\delta=n$ and $v(A)=n=H\cdot A$. By the definition of $U$ in Section~\ref{sec:preliminaries}, we have $U=\frac{H\cdot A}{A^2}A$. Choose a sufficiently small positive rational number $\eta$ and set $M=H+\eta(H-U)$.

We verify conditions~(\ref{cond:nef})--(\ref{cond:bounds}) in the proof of Proposition~\ref{prop:negative-configuration}. Condition~(\ref{cond:nef}): Since $H-A$ is ample, $M-A$ is ample for sufficiently small $\eta>0$. Hence $M$ is ample. Since all the blowups are performed along the smooth curve $A$, we have $\widetilde A=\pi^*A-F$. Thus,
$$
\pi^*M-F=\pi^*(M-A)+\widetilde A.
$$
Since $\pi^*(M-A)$ is nef, the right-hand side has nonnegative intersection with every irreducible curve on $X$ other than $\widetilde A$. Moreover,
$$
(\pi^*M-F)\cdot\widetilde A=M\cdot A-v(A)=0.
$$
Hence $\pi^*M-F$ is nef.

Condition~(\ref{cond:positive}): By the definition of $M$, we have $H = \frac{1}{1+\eta} M + \frac{\eta}{1+\eta} U$. Since $U$ is a positive multiple of $A$, $H$ can be expressed as a linear combination of $A$ and $M$ with positive coefficients. Moreover, $A$ and $M$ are numerically independent since $H$ is not proportional to $A$.

 Condition~(\ref{cond:intersections}): Since $(H-U)\cdot A=0$, we have $M\cdot A=H\cdot A=v(A)$.

 Condition~(\ref{cond:bounds}): Since $M-A$ is ample, we have $H\cdot M > H\cdot A = \delta$. On the other hand, the Hodge index theorem gives $(H-U)^2 < 0$. Hence, $H\cdot M = H^2 + \eta(H-U)^2 < H^2$. Thus, $\delta < H\cdot M < H^2$.

We can now apply the induction and the final step in the proof of Proposition~\ref{prop:negative-configuration} to obtain
$$
D'\equiv\sum_{i=1}^rd_iC_i+d_BB,
$$
where all the coefficients are strictly positive. Since $A=C_1$ and $D=D'+\varepsilon A$, we have
$$
D\equiv(d_1+\varepsilon)C_1+\sum_{i=2}^rd_iC_i+d_BB.
$$
Hence Lemma~\ref{lem:support-entry} and formula~\eqref{eq:positive-part} also apply to $D$. We first show that $\widetilde A$ is the first non-exceptional curve to enter the negative part. From now on, $H,M,v$ and $\delta$ refer to the data obtained just before the construction of the bridge curve. We express $D$ as $D=\lambda H+\varepsilon A$, where $\lambda>0$. For $A$, we have $a_m\frac{D\cdot A}{v_m(A)}=\lambda+\varepsilon\frac{A^2}{H\cdot A}$. For $i\geq 2$, we have $a_m\frac{D\cdot C_i}{v_m(C_i)}=\lambda+\varepsilon\frac{A\cdot C_i}{H\cdot C_i}$. By the intersection inequality in Section~\ref{sec:preliminaries} and condition~(\ref{cond:intersections}), we have
$$
A\cdot C_i
\geq\frac{v(A)v(C_i)}{\delta}
=\frac{(H\cdot A)(H\cdot C_i)}{\delta}.
$$
By the Hodge index theorem and condition~(\ref{cond:bounds}), we have $(H\cdot A)^2\geq H^2A^2>(H\cdot M)A^2>\delta A^2$. Hence
$$
\frac{A^2}{H\cdot A}
<
\frac{H\cdot A}{H\cdot M}
<
\frac{H\cdot A}{\delta}
\leq
\frac{A\cdot C_i}{H\cdot C_i}
\qquad(2\leq i\leq r).
$$
For the bridge curve $B$, since $v_m(B)=a_mH\cdot B+1$ and $A\cdot M=H\cdot A$, we have
$$
\begin{aligned}
a_m\frac{D\cdot B}{v_m(B)}
&=
\frac{D\cdot(B/a_m)}
{H\cdot(B/a_m)+1/a_m^2}\longrightarrow
\frac{D\cdot M}{H\cdot M}=\lambda+\varepsilon\frac{H\cdot A}{H\cdot M}.
\end{aligned}
$$
Therefore, for sufficiently large $m$, we have $\frac{D\cdot A}{v_m(A)}<\frac{D\cdot B}{v_m(B)}$ and $\frac{D\cdot A}{v_m(A)}<\frac{D\cdot C_i}{v_m(C_i)}$ for $2\leq i\leq r$. Hence $\widetilde A$ is the first non-exceptional curve to enter the negative part.

Let $\tau$ be the second entry time of the non-exceptional curves and set $x=n_1(\tau)$. At $t=\tau$, $\widetilde A$ is the only non-exceptional component of $N_\tau$. By~\eqref{eq:positive-part}, we have
$$
P_\tau\equiv\pi^*(D-xA)-\frac{\tau-xv_m(A)}{\delta_m}F_m.
$$ 
Suppose that $\widetilde C_j$ enters the negative part at $t=\tau$ for some $j\geq2$. Then we must have $P_\tau \cdot \widetilde{A} = 0$ and $P_\tau \cdot \widetilde{C}_j = 0$. Consequently, $\frac{(D-xA) \cdot A}{v_m(A)} = \frac{(D-xA) \cdot C_j}{v_m(C_j)}$. Substituting $D-xA = \lambda H + (\varepsilon-x)A$ and $v_m(C_i) = a_m H \cdot C_i$, we obtain $(\varepsilon-x) \left( \frac{A^2}{H \cdot A} - \frac{A \cdot C_j}{H \cdot C_j} \right) = 0$. By the strict inequality proved above, the second factor is negative. Hence $x=\varepsilon$ and $D-xA=\lambda H$. Since $P_\tau\cdot\widetilde A=0$, we obtain
$$
\frac{\tau-\varepsilon v_m(A)}{\delta_m}
=\frac{\lambda H\cdot A}{v_m(A)}
=\frac{\lambda}{a_m}.
$$
Therefore, $P_\tau\equiv\lambda\pi^*H-\frac{\lambda}{a_m}F_m$. Intersecting with $\widetilde B$, we obtain
$$
\begin{aligned}
P_\tau \cdot \widetilde{B}= \lambda H \cdot B - \frac{\lambda}{a_m}v_m(B) = \lambda H \cdot B - \frac{\lambda}{a_m}(a_m H \cdot B + 1) = -\frac{\lambda}{a_m} < 0.
\end{aligned}
$$
This contradicts the nefness of $P_\tau$. Hence none of the curves $\widetilde C_j$ with $j\geq2$ enters the negative part at $t=\tau$. Therefore, $\widetilde B$ is the unique second non--exceptioanl curve which enters in $N_t$.

It remains to rule out the simultaneous entry of two of the remaining curves. We choose $T$ as in the proof of Proposition~\ref{prop:even}, before fixing $m$ and constructing $B_m$. Using the same notation as in that proof, we have $1\in I$, since $\widetilde C_1$ entered first. Hence $A\cdot Z=0$, and
$$
D\cdot Z=\lambda H\cdot Z+\varepsilon A\cdot Z=0.
$$
The rest of the proof is the same as in Proposition~\ref{prop:even}.
\end{proof}

\section{Proof of Theorem~\ref{thm:main}.}\label{sec:main-proof}

Consider the flag $Y_\bullet=(X\supset E\supset\{p\})$. Suppose that exactly one curve enters the negative part at $t=\tau$, where $0<\tau<\mu$. For sufficiently small $h>0$, consider the connected component of $\operatorname{Supp}(N_{\tau+h})$ containing this curve. By Proposition~3.3 of Roé–Szemberg~\cite{RS22}, we have the following.

- There is a lower vertex with first coordinate $\tau$ if and only if this connected component passes through $p$.

- There is an upper vertex with first coordinate $\tau$ if and only if this connected component meets $E$ at a point other than $p$.

\begin{proof}[Proof of Theorem~\ref{thm:main}]

By Theorem~6.4 of Lazarsfeld–Mustaţă~\cite{LM09}, the length of the vertical cross-section of the polygon at $t$ is $P_t\cdot E$. Since $P_0\cdot E=\pi^*D\cdot E=0$ and $P_\mu\equiv0$ by Lemma~\ref{lem:support-entry}, the vertical cross-sections at both endpoints are single points. Thus, each endpoint contributes one vertex. Since $D$ is ample, the polygon has positive area. By convexity, every interior vertical cross-section has positive length. Hence the upper and lower vertices with the same first coordinate are distinct.

By Proposition~\ref{prop:negative-configuration} and Lemma~\ref{lem:support-entry}, the support of $N_t$ is connected and meets $E$ at $q$ for every $0<t\leq\mu$. Moreover, it passes through $p$ if and only if $\widetilde B$ is a component of $N_t$. Thus, the entry of each non-exceptional curve contributes an upper vertex. It also contributes a lower vertex if the bridge curve $\widetilde{B}$ enters at the same time or has already entered. Since the coefficients of $N_t$ are affine functions of $t$ on each interval where its support is fixed, no other interior vertices occur~\cite[Section~2]{RS22}. We distinguish three cases.

\begin{itemize}

 \item  The even case. For $r\geq1$, by Proposition~\ref{prop:even}, the bridge curve enters first and all the non-exceptional curves enter at distinct times. When $r=0$, the bridge curve is the only non-exceptional curve in the configuration. In both cases, each of the $r+1$ non-exceptional curves contributes two vertices. Thus,
$$
\#\operatorname{Vert}\Delta_{Y_\bullet}(\pi^*D)
=2+2(r+1)=2r+4.
$$
For $0\leq r\leq\rho(S)-1$, we obtain all even integers from $4$ to $2\rho(S)+2$.

 \item  The odd case. By Proposition~\ref{prop:odd}, $\widetilde A$ enters first, followed by $\widetilde B$. The entry of $\widetilde A$ contributes only one upper vertex, while each of the remaining $r$ non-exceptional curves contributes two vertices. Thus,
$$
\#\operatorname{Vert}\Delta_{Y_\bullet}(\pi^*D)
=2+1+2r=2r+3.
$$
For $1\leq r\leq\rho(S)-1$, we obtain all odd integers from $5$ to $2\rho(S)+1$.

 \item  The case of three vertices. We use the construction in the even case with $r=0$ and choose a point $p'\in E\setminus\{p,q\}$. Consider the flag
$$
Y'_\bullet=(X\supset E\supset\{p'\}).
$$
When $\widetilde B$ enters the negative part, the corresponding connected component meets $E$ at $p$ and $q$, but does not pass through $p'$. Hence the entry of $\widetilde B$ contributes only one upper vertex. Therefore,
$$
\#\operatorname{Vert}\Delta_{Y'_\bullet}(\pi^*D)=2+1=3.
$$
\end{itemize}

Thus, we obtain a Newton–Okounkov polygon with exactly $k$ vertices for every integer $3\leq k\leq2\rho(S)+2$. This completes the proof of Theorem~\ref{thm:main}.

\end{proof}

\bibliographystyle{amsplain}
\bibliography{NOB}

@book{Laz04,
  author = {Lazarsfeld, Robert},
  title = {Positivity in Algebraic Geometry {I}: Classical Setting: Line Bundles and Linear Series},
  series = {Ergebnisse der Mathematik und ihrer Grenzgebiete. 3. Folge},
  volume = {48},
  publisher = {Springer-Verlag},
  address = {Berlin},
  year = {2004}
}

@article{Kle98,
  author = {Kleiman, Steven L.},
  title = {Bertini and his two fundamental theorems},
  journal = {Rend. Circ. Mat. Palermo (2) Suppl.},
  number = {55},
  pages = {9--37},
  year = {1998}
}

@article{LM09,
  author = {Lazarsfeld, Robert and Musta{\c{t}}{\u{a}}, Mircea},
  title = {Convex bodies associated to linear series},
  journal = {Ann. Sci. {\'E}c. Norm. Sup{\'e}r. (4)},
  volume = {42},
  number = {5},
  pages = {783--835},
  doi = {10.24033/asens.2109},
  year = {2009}
}

@article{RS22,
  author = {Ro{\'e}, Joaquim and Szemberg, Tomasz},
  title = {On the number of vertices of {Newton--Okounkov} polygons},
  journal = {Rev. Mat. Iberoam.},
  volume = {38},
  number = {5},
  pages = {1383--1397},
  doi = {10.4171/RMI/1369},
  year = {2022}
}

@article{GR21,
  author = {Gignac, William and Ruggiero, Matteo},
  title = {Local dynamics of non-invertible maps near
           normal surface singularities},
  journal = {Mem. Amer. Math. Soc.},
  volume = {272},
  number = {1337},
  pages = {xi+100},
  doi = {10.1090/memo/1337},
  year = {2021}
}

@book{CA00,
  author = {Casas-Alvero, Eduardo},
  title = {Singularities of Plane Curves},
  series = {London Mathematical Society Lecture Note Series},
  volume = {276},
  publisher = {Cambridge University Press},
  address = {Cambridge},
  year = {2000},
  doi = {10.1017/CBO9780511569326}
}

@book{Har77,
  author = {Hartshorne, Robin},
  title = {Algebraic Geometry},
  series = {Graduate Texts in Mathematics},
  volume = {52},
  publisher = {Springer-Verlag},
  address = {New York},
  year = {1977}
}

@article{Oko96,
  author = {Okounkov, Andrei},
  title = {{Brunn--Minkowski} inequality for multiplicities},
  journal = {Invent. Math.},
  volume = {125},
  number = {3},
  pages = {405--411},
  year = {1996},
  doi = {10.1007/s002220050081}
}

@article{KK12,
  author = {Kaveh, Kiumars and Khovanskii, Askold G.},
  title = {{Newton--Okounkov} bodies, semigroups of integral points, graded algebras and intersection theory},
  journal = {Ann. of Math. (2)},
  volume = {176},
  number = {2},
  pages = {925--978},
  year = {2012},
  doi = {10.4007/annals.2012.176.2.5}
}

@article{KLM12,
  author = {K{\"u}ronya, Alex and Lozovanu, Victor and Maclean, Catriona},
  title = {Convex bodies appearing as {Okounkov} bodies of divisors},
  journal = {Adv. Math.},
  volume = {229},
  number = {5},
  pages = {2622--2639},
  year = {2012},
  doi = {10.1016/j.aim.2012.01.013}
}

@article{MFNR25,
  author = {Moyano-Fern{\'a}ndez, Julio-Jos{\'e} and Nickel, Matthias and Ro{\'e}, Joaquim},
  title = {{Newton--Okounkov} bodies and {Picard} numbers on surfaces},
  journal = {Publ. Mat.},
  volume = {69},
  number = {1},
  pages = {3--25},
  year = {2025},
  doi = {10.5565/PUBLMAT6912501}
}

@misc{Yu25,
  author = {Yu, Yue},
  title = {{Newton--Okounkov} polygons with a small number of vertices and {Picard} number},
  howpublished = {Preprint, \href{https://arxiv.org/abs/2501.18519}{arXiv:2501.18519}},
  year = {2025},
  archivePrefix = {arXiv},
  eprint = {2501.18519}
}

@article{GMMM25,
  author = {Galindo, Carlos and Monserrat, Francisco and
            Moreno-{\'A}vila, Carlos-Jes{\'u}s and
            Moyano-Fern{\'a}ndez, Julio-Jos{\'e}},
  title = {On the valuative {Nagata} conjecture},
  journal = {Res. Math. Sci.},
  volume = {12},
  number = {1},
  pages = {Paper No.~18},
  year = {2025},
  doi = {10.1007/s40687-025-00500-2}
}

\end{document}